# Doubling the square with Plato in Grades 5 and 6

Alexis Gautreau* and Dominique Héguiaphal**

* Cité scolaire Rodin, Paris, France – alexisgautreau00@gmail.com

** École primaire Arago, Paris, France – dominique.heguiaphal@ac-paris.fr

**Abstract.** We report on a classroom study conducted in mathematics lessons in Grades 5 and 6 in France. Pupils explored the problem of constructing a square with twice the area of a given square by reading an extract from Plato’s *Meno*. We had two aims: to engage pupils with the mathematical problem itself and to develop their reading comprehension.

**Keywords:** historical texts, French language and literacy education, Cycle 3, area, enlargement of geometric figures, geometric vocabulary

## I. The classroom study

In the 2016–2017 school year, as members of the Paris IREM M.:A.T.H. working group on Cycle 3, we designed a teaching sequence for CM2 and sixième (Grades 5 and 6, the final year of primary school and the first year of lower secondary school, respectively). Pupils studied the problem of doubling the square through an extract from Plato’s *Meno*. The sequence formed part of a wider national project undertaken by the IREM M.:A.T.H. group on the use of historical sources and works of cultural heritage in mathematics teaching in Cycle 3.[1]

[1] The project led to the publication of *Passerelles : enseigner les mathématiques par leur histoire au cycle 3*, edited by M. Moyon and D. Tournès.

The sequence comprised three one-hour lessons, although adaptations could shorten or extend it. We taught it to one Grade 5 class and one Grade 6 class in the 13th arrondissement of Paris. We plan to teach a revised version in Cycle 3 classes in 2018 to extend the study. We recorded and transcribed the lessons in both classes and collected the pupils’ written work for analysis. These records allowed us to confirm, refine or reject some of the predictions from our *a priori* analysis.

Three experienced teachers designed and taught the sequence: Dominique Héguiaphal (Grade 5), Alexis Gautreau (Grade 6) and Renaud Chorlay (a teacher educator at the ESPE and a researcher at the LDAR). Alongside our account of the sequence, we consider what this approach can achieve and where its limits lie, both in helping pupils understand Plato’s text and in using the text to support their mathematical activity.

The only new mathematical idea in the sequence lies at the very heart of the text: doubling the side length of a square does not produce a square with twice the area. In other respects, the sequence draws on ideas that pupils have already encountered. Using geometric instruments to check the defining properties of a square and comparing areas with and without measurement give pupils opportunities to draw on prior knowledge. Pupils repeatedly take on the role of experts: they use what they know to tackle a geometric problem and to rephrase, and even criticise, expressions that sometimes differ markedly from those we use today. They must also assess the quality of the arguments in the text and justify some of its claims.

We are, of course, far from the first to work with this text. The problem in the *Meno* is a classic, and Kosyvas and Baralis (2010) have already reported a classroom study in *Repères IREM*. We chose a different approach. The problem lends itself to work in a numerical setting: pupils might, for example, find an approximate value or upper and lower bounds for the length of the diagonal of the square of double area. Following Socrates, we chose to focus on geometric quantities. Pupils would use the area and length measurements given in the text only to check results obtained by cutting and reassembling shapes. Alongside the enslaved boy, our pupils sought the “line” on which a square of double area could be constructed. When given the choice of calculating the area of the final square from measurements or working by folding, cutting and reassembling, every pupil chose the latter. They showed no inclination to work numerically, although our *a priori* analysis had led us to expect most Grade 6 pupils to choose the numerical approach.

By exploring a mathematical question with pupils through a text from the classical tradition, we also hoped to give the question a historical and cultural dimension. We wanted pupils to see it as a central problem in the intellectual world of classical Greece and hoped that this would give the problem greater significance for them. We therefore designed the sequence around both the problem posed in the *Meno*—doubling the area of a given square—and the text of the *Meno* itself (Plato, 1967). Our motivation was thus twofold.

## II. Reading a challenging text in Cycle 3

When we ask pupils to work on the text of the *Meno*, we as teachers must engage with the difficulties it poses. Our decision to do so has a rationale in both the French language curriculum and research on the teaching of French, particularly research on reading comprehension.

In designing the sequence, we drew on the analysis of the cognitive and instructional demands of reading comprehension developed by the authors of the *Lector & Lectrix* teaching materials (Cèbe & Goigoux, 2009). They remind us that understanding a text calls on several kinds of skill. Readers must decode written language (the everyday sense of “being able to read”), draw on linguistic and textual knowledge (syntax, vocabulary, punctuation, connectives, and so on), and bring to bear their knowledge of what the text refers to (here, largely mathematical objects). They also need strategic skills to regulate, monitor and evaluate their own reading. As Cèbe and Goigoux observe:

> To understand a text, readers must draw on all these skills simultaneously to carry out two broad kinds of processing: local processing, which gives them access to the meaning of phrases and sentences, and more global processing, through which they construct a coherent mental representation of the whole. […] This latter process, known as semantic integration, is cyclical: each new set of information leads readers to reorganise the representation they are building step by step. […] This requires sufficient flexibility to accept that their initial representations are provisional and therefore open to revision. (Cèbe & Goigoux, 2009, p. 7, translated from the French)

The particular features of the *Meno* led us to design the sequence so as to support individual pupils and the class as a whole in this process of semantic integration. We drew on the following teaching strategies from *Lector & Lectrix* to provide this support (adapted from Cèbe & Goigoux, 2009, pp. 17–20).

- **Help pupils take an active role and monitor their own reading.** […] We ask them to assess how confident they are in their understanding (“I’m sure”, “I’m almost sure”, “I’m not at all sure”).
- **Invite pupils to fill in gaps in the text.** Readers must work with the text, going a little beyond what it explicitly says while respecting the limits it sets on interpretation (the “rights of the text”).
- **Encourage pupils to consider what the characters are thinking.** […] What are their goals for the future and their reasons for acting in light of the past? What do they feel? What do they know, and how do they reason?
- **Use recall and reformulation to help pupils learn how to remember.** We give them repeated opportunities to paraphrase and rephrase.

- **Make vocabulary a continuing focus.** Teachers can explain words before or during reading. Pupils can also learn to form hypotheses about the meaning of an unfamiliar word.

These insights from research on the teaching of French helped us analyse what makes the text initially so difficult to approach. We divided the extract into three parts corresponding to the three stages in the enslaved boy’s solution of the problem in the *Meno*.

The sequence comprised three one-hour lessons.

- **Lesson 1.** Pupils encounter the text, learn about its context and see how it poses the problem of doubling the square.
- **Lesson 2.** Pupils compare their answers with the boy’s and establish why doubling the side does not solve the problem.
- **Lesson 3.** Pupils encounter Socrates’ answer and decide whether to accept or reject it. The class then reviews the overall structure of the text and its philosophical significance.

The pupils’ work suggests two distinct ways of approaching the task of understanding a text. Consider its opening sentence. Neither its vocabulary nor its syntax is particularly difficult, yet it refers to an earlier exchange between Socrates and Meno that the pupils had not read. Higher-attaining pupils tended to mark the sentence in a colour indicating that they felt they had not understood it (see Figure 1). Lower-attaining pupils tended to report that they were sure they understood it. In Cèbe and Goigoux’s terms, the former were trying to fill a gap in the text, whereas the latter were processing it locally without attempting to construct a coherent mental representation of the whole.

This distinction, familiar to colleagues who teach French, seems important whenever we introduce historical texts into mathematics lessons. In planning such lessons, teachers need to recognise both approaches and find ways of making it explicit to all pupils that understanding a text involves processing it as a whole.

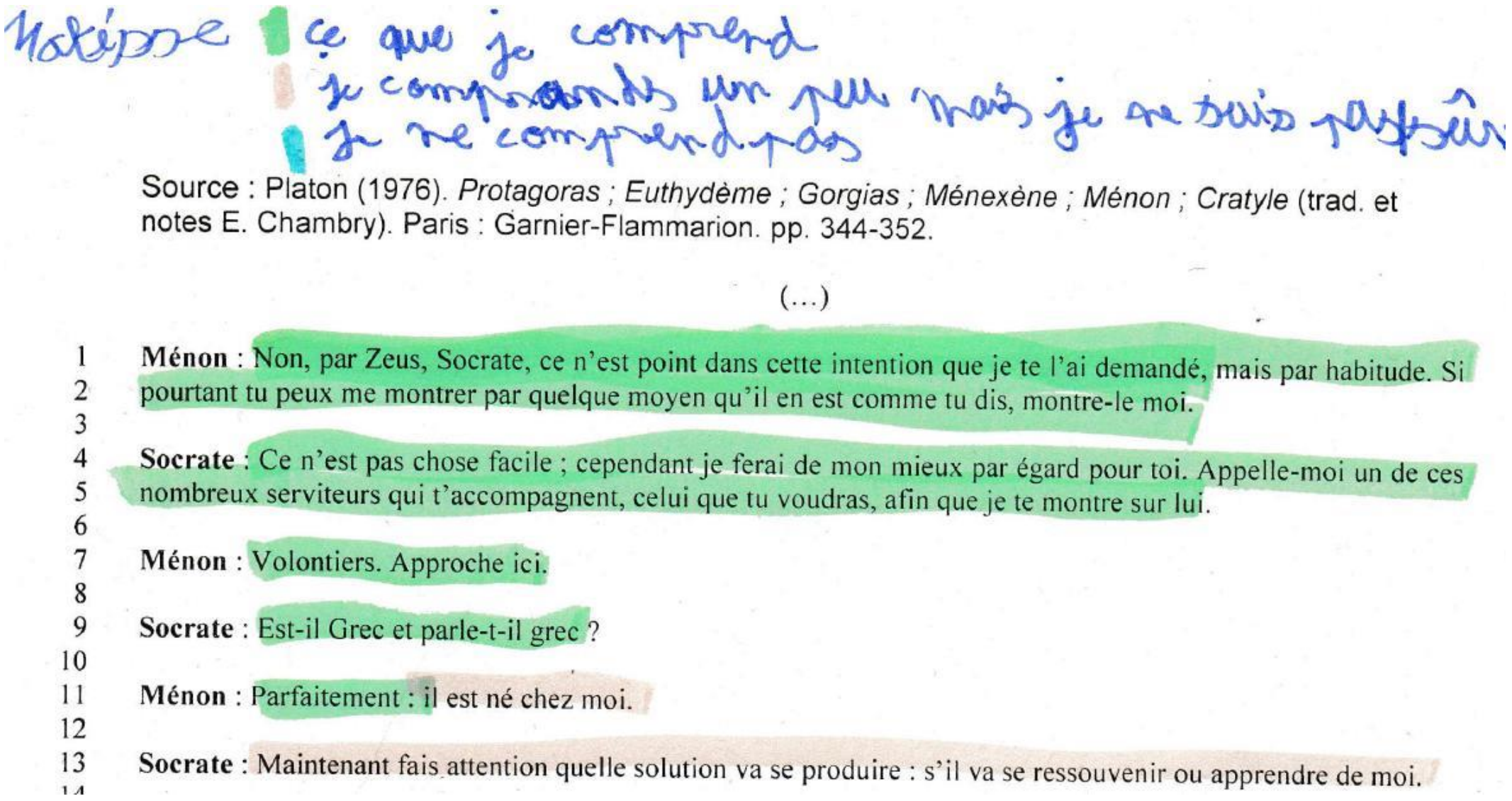

Natéppe

ce que je comprend

je comprands un peu mais je ne suis pas sûr

je ne comprend pas

Source : Platon (1976). *Protagoras ; Euthydème ; Gorgias ; Ménexène ; Ménon ; Cratyle* (trad. et notes E. Chambry). Paris : Garnier-Flammarion. pp. 344-352.

(…)

**Ménon** : Non, par Zeus, Socrate, ce n’est point dans cette intention que je te l’ai demandé, mais par habitude. Si pourtant tu peux me montrer par quelque moyen qu’il en est comme tu dis, montre-le moi.

**Socrate** : Ce n’est pas chose facile ; cependant je ferai de mon mieux par égard pour toi. Appelle-moi un de ces nombreux serviteurs qui t’accompagnent, celui que tu voudras, afin que je te montre sur lui.

**Ménon** : Volontiers. Approche ici.

**Socrate** : Est-il Grec et parle-t-il grec ?

**Ménon** : Parfaitement : il est né chez moi.

**Socrate** : Maintenant fais attention quelle solution va se produire : s’il va se ressouvenir ou apprendre de moi.

*Figure 1. A pupil uses three colours to indicate degrees of understanding.*

**Pupil’s key, from top to bottom:** “what I understand”; “I understand a little, but I’m not sure”; “I don’t understand”.

**Dialogue shown in Figure 1 (translated from the French).**

**Meno:** No, by Zeus, Socrates, that was not why I asked you. I asked out of habit. But if you can somehow show me that things are as you say, show me.

**Socrates:** It is no easy matter, but for your sake I shall do my best. Call over any one of the many servants who accompany you, whichever you like, so that I can show you by questioning him.

**Meno:** Gladly. Come here.
**Socrates:** Is he Greek, and does he speak Greek?
**Meno:** Certainly. He was born in my household.
**Socrates:** Now pay attention to what happens: will he recollect, or will he learn from me?

# III. What the sequence reveals about pupils’ mathematical activity

The sequence appears to offer pupils a way into geometric argumentation at a stage when we are not yet aiming at “proof” in the sense the term acquires in Cycle 4. First, the text is itself argumentative: Socrates and the boy exchange arguments about figures and quantities. Second, pupils must both work out an answer to the problem and make sense of the arguments in the dialogue well enough to evaluate them.

## 1. The problem and its epistemological obstacles

In this dialogue, Socrates seeks to convince the Greek citizen Meno that all knowledge is already available within us, provided we question ourselves sufficiently to recollect it. To support this claim, Socrates summons one of the boys enslaved in Meno’s household and, in his master’s presence, has him “rediscover” the celebrated method for doubling the area of a square. Like our pupils, the boy initially thinks that doubling the side length will suffice. With Socrates’ guidance, however, he comes to see that the tilted square (Figure 2D), whose sides are diagonals of the four small squares, has twice the area of the original square.

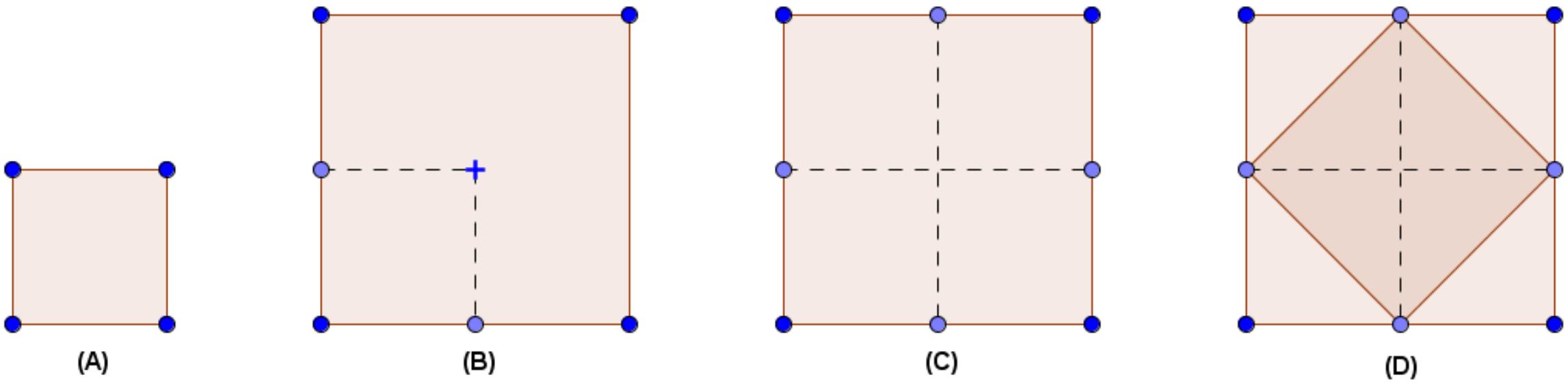

*Figure 2. Constructing a square with twice the original area.*

The problem draws on several ideas central to Cycle 3: using precise vocabulary to describe fairly complex geometric figures, characterising familiar quadrilaterals (in particular, checking that the “tilted” quadrilateral is indeed a square), comparing areas with and without measurement, and relating units of length to units of area. The boy’s error also gives us an opportunity to address two epistemological obstacles: the difficulty of distinguishing two quantities associated with the same plane figure (the length of its boundary and the area of the region it encloses), and the fact that lengths and areas are not proportional when a figure is enlarged or reduced.

Both obstacles are well documented in mathematics education research. Pupils may have difficulty distinguishing the length of a region’s boundary from its area. The linear model also exerts a strong pull, even where it breaks down in enlargement and reduction: doubling the side length of a square does not double its area. Although we expect pupils to have some familiarity with quadrilaterals and area comparisons, we cannot assume that they have mastered either of these more difficult points. We designed the sequence to bring pupils face to face with these difficulties so that they might become aware of them.

The two obstacles play somewhat different roles. Pupils begin to distinguish length from area as soon as area is introduced in Cycle 3. Since our sequence is intended for Grades 5 and 6, we can expect some familiarity with the distinction. Pupils in the same class are nevertheless likely to be at different stages in developing this understanding. Hence the importance of whole-class discussions in which pupils and teachers exchange arguments and explore ways of expressing them. The second obstacle concerns how area depends on perimeter (or on a characteristic length such as the side length of a square) under enlargement or reduction. This quadratic, and hence nonlinear, relationship is seldom encountered in Cycle 3. We can hardly expect pupils to overcome the obstacle at a single encounter. Our aim here is modest: by the end of the sequence, we would like pupils to be able to say that doubling the side length of a square does not double its area, and to justify this claim by giving a counterexample.

## 2. A closer look at the distinction between length and area

In the text, Socrates describes a square “two feet on each side” and draws the boy’s attention to the fact that the “space” of the square is “four feet”. We then give pupils the following prompt to discuss in pairs:

> The sentence “The space, then, is twice two feet” (line 20) is very important. Take a few minutes to think and write down your answers to these two questions.
>
> • Can you explain what Socrates is talking about?
>
> • Do you agree with him?
>
> You can write sentences or sketch figures freehand. You can use colour. Anything goes.

In both classes, pupils recognised that Socrates was talking about the area of the square. Figure 3 reproduces extracts from three Grade 5 pupils’ work.

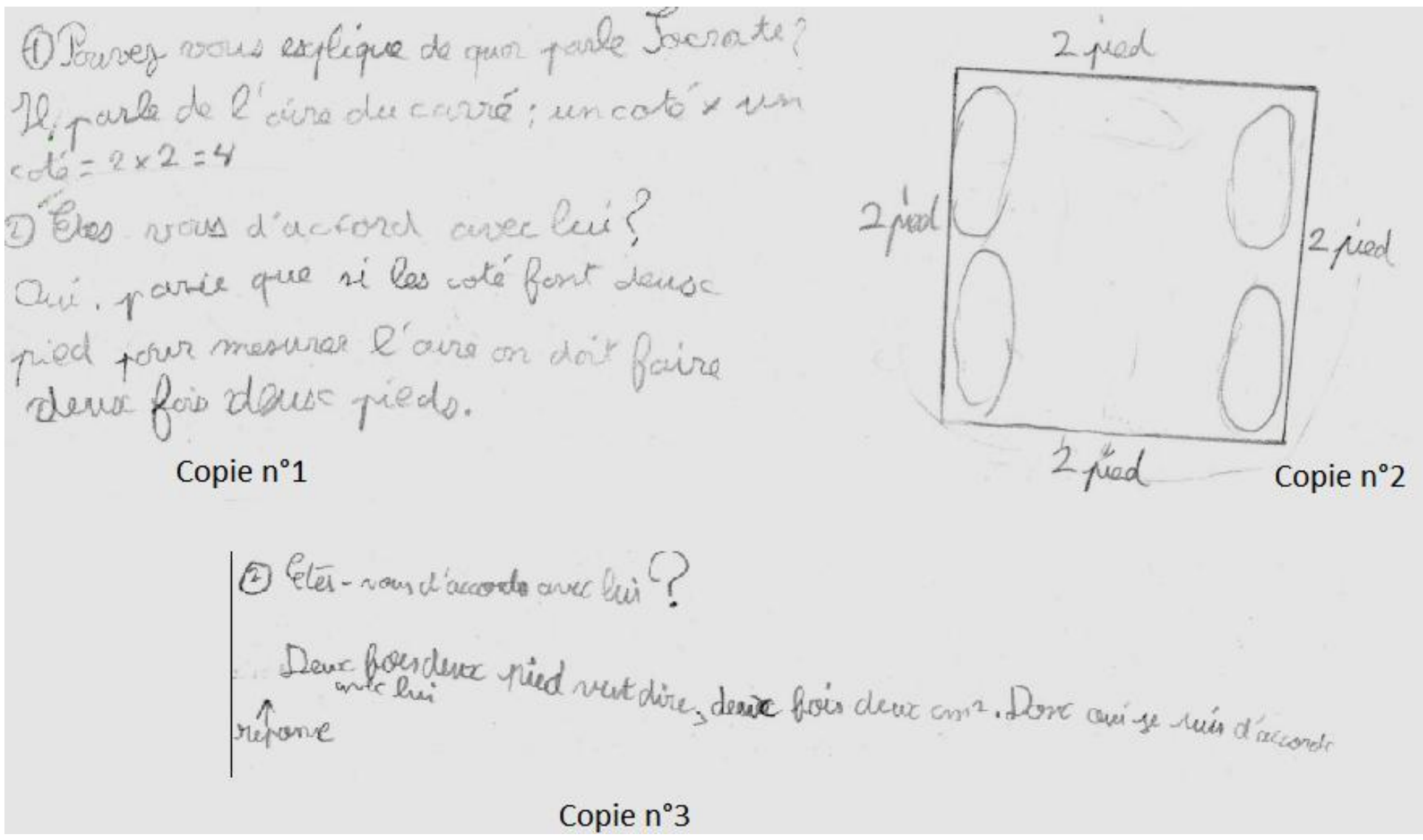

*Figure 3. Extracts from three Grade 5 pupils’ written work.*

**Sample 1.** “He’s talking about the area of the square; one side × one side = $2 \times 2 = 4$.” “Yes, because if the sides are two feet, to measure the area you have to do two times two feet.”

**Sample 2.** The pupil has labelled each side “2 feet” and drawn four feet inside the square.

**Sample 3.** “Two times two feet means, two times two $cm^2$. So I agree with him.”

Sample 1 is typical of the most common response. Many pupils simply endorsed the claim with “yes, because $2 \times 2 = 4$”. Sample 2 illustrates how a drawing can accommodate the ambiguity in the text: the feet drawn inside the square represent lengths (along their longer sides) and, presumably, feet as units of area (through the portions of the region on which they are drawn). Sample 3 is a rare instance of a pupil recalling the role of the square in designating a unit of area. A whole-class discussion is needed to bring out the difficulty with Socrates’ use of the same word for a unit of length and the associated unit of area. Pupils readily accept the term “square foot” for the unit of area, and some may suggest it themselves. Another possibility is to distinguish between “feet of length” and “feet of area”.

## 3. Using reformulation to make geometric language more precise

Plato’s geometric vocabulary was less precise than the language used in mathematics lessons in Grades 5 and 6 today. As Socrates describes the figure to the boy, he draws it, but the reader cannot see it. The text also abounds in lexical ambiguities. Alongside the ambiguity between units of length and area, “space” can mean either a region or its area, and “lines” can mean sides or diagonals. The text begins with the construction of a figure. At this point it is unclear whether Socrates means sides or diagonals by “lines”, so several different figures can be drawn. We initially left pupils to interpret Plato’s construction instructions for themselves. Only by attending to the context and reading on could they decide which figure was intended. Indeed, the first part of the text amounts to a set of geometric construction instructions: readers must continually rephrase them to resolve lexical ambiguities and revise their initial mental representation of the figure.

The objectives set out in the French curriculum for Cycle 3 include identifying elementary geometric objects within complex figures and using standard geometric notation to name them. Plato’s text allows pupils to see the value, and even the necessity, of precise, unambiguous terminology. It also gives them an opportunity to use that terminology themselves by recasting the text as a set of construction instructions of the kind expected in Grades 5 and 6. The pupils’ work and the classroom recordings show that engaging with the text neither confused pupils nor reinforced ambiguous uses of geometric vocabulary. To construct the figure by following the historical text in sequence, every pupil had to reformulate its geometric language step by step.